\pdfoutput=1
\documentclass[11pt,letterpaper]{article}
\usepackage[T1]{fontenc}
\usepackage{lmodern}
\usepackage{amsmath,amssymb,amsthm,booktabs,array,xcolor}
\usepackage[textwidth=6.23in,textheight=8.94in,centering,headheight=14pt,headsep=16pt,footskip=24pt]{geometry}
\definecolor{ink}{HTML}{163D56}
\definecolor{accent}{HTML}{075C69}
\PassOptionsToPackage{spaces,obeyspaces}{url} 
\usepackage[colorlinks,linkcolor=accent,citecolor=accent,urlcolor=accent,bookmarksnumbered]{hyperref}
\input{glyphtounicode}
\pdftrailerid{}
\hypersetup{pdfauthor={Carlos M. da Fonseca, Dev D. Goyal},pdftitle={The multiplicative Merino-Welsh conjecture for simple graphs}}
\makeatletter
\def\ps@paper{%
  \def\@oddhead{\small\color{ink}\textsc{The multiplicative Merino--Welsh conjecture for simple graphs}\hfill\thepage}%
  \let\@evenhead\@oddhead\let\@oddfoot\@empty\let\@evenfoot\@empty}
\renewcommand{\section}{\@startsection{section}{1}{0pt}{-3ex plus -.6ex minus -.2ex}{1.25ex plus .2ex}{\normalfont\Large\bfseries\color{ink}}}
\renewcommand{\subsection}{\@startsection{subsection}{2}{0pt}{-2.3ex plus -.5ex minus -.2ex}{.85ex plus .2ex}{\normalfont\large\bfseries}}
\renewcommand{\paragraph}{\@startsection{paragraph}{4}{0pt}{1.8ex plus .2ex minus -.2ex}{-.65em}{\normalfont\bfseries}}
\makeatother
\newtheorem{theorem}{Theorem}
\newtheorem{corollary}[theorem]{Corollary}
\newtheorem{lemma}{Lemma}[section]
\newtheorem{proposition}[lemma]{Proposition}
\theoremstyle{definition}

\theoremstyle{remark}
\newtheorem{remark}[lemma]{Remark}
\newcommand{\EE}{\mathbb E}
\newcommand{\PP}{\mathbb P}
\newcommand{\RR}{\mathbb R}
\newcommand{\CC}{\mathbb C}
\newcommand{\Id}{\mathrm{Id}}
\newcommand{\one}{\mathbf{1}}
\newcommand{\typ}[1]{\mathsf{#1}}
\newcommand{\file}[1]{\nolinkurl{#1}}
\newcommand{\del}{\mathbin{\backslash}}
\newcommand{\T}{\mathsf{T}}
\newcommand{\ex}{\operatorname{ex}}
\DeclareMathOperator{\diag}{diag}
\DeclareMathOperator{\Bern}{Bernoulli}
\newcommand{\bibstart}{\begingroup\small\raggedright\setlength{\parskip}{0pt}}
\newcommand{\bibfinish}{\endgroup}

\begin{document}
\thispagestyle{plain}
\renewcommand{\thefootnote}{\fnsymbol{footnote}}
\begin{center}
{\LARGE\bfseries\color{ink} The multiplicative Merino--Welsh conjecture\\[4pt]
for simple graphs\par}
\vspace{10pt}
{\large Carlos M. da Fonseca\par}
\vspace{2pt}
{\small Kuwait College of Science and Technology, Doha District, Safat 13133, Kuwait\\
\href{mailto:c.dafonseca@kcst.edu.kw}{\texttt{c.dafonseca@kcst.edu.kw}}\par}
\vspace{8pt}
{\large Dev D. Goyal\footnotemark[1]\par}
\vspace{2pt}
{\small Independent Researcher\\
\href{mailto:dev@dvgyl.com}{\texttt{dev@dvgyl.com}}\par}
\vspace{8pt}
23 December 2026
\end{center}
\footnotetext[1]{An earlier deposit by the second author (\cite{Goyal26z}, 13 December 2026) proves the inequality for multigraphs of maximum degree at most four and for plane graphs with all face lengths at most four, and proves $T_G(x,0)T_G(0,x)\ge B(G)^2$ for thresholds $x>2$ ($x\ge 101/50$ for graphic matroids and $x\ge 21/10$ for regular matroids). Theorem~\ref{thm:main} does not appear there, and the proof in this paper does not use those results.}
\setcounter{footnote}{0}
\renewcommand{\thefootnote}{\arabic{footnote}}

\begin{abstract}
Let $G$ be a finite multigraph without loops or bridges, and let $A(G)$, $D(G)$, and $B(G)$ be the numbers of its acyclic orientations, totally cyclic orientations, and maximal spanning forests. The multiplicative Merino--Welsh conjecture, proposed by Conde and Merino, asserts that $A(G)\,D(G)\ge B(G)^2$. We prove this conjecture for all bridgeless simple graphs, and hence also for the full $2$-subdivision $S(H)$ of every finite bridgeless multigraph $H$. More generally, if $\ex(G)$ denotes the parallel excess of a loopless bridgeless multigraph $G$---the minimum number of edges that must be deleted to make $G$ simple---we prove that
\[
 B(G)^2\ \le\ \left(\frac{15}{14}\right)^{\ex(G)} A(G)\,D(G).
\]
Ordinary deletion--contraction stalls whenever every edge belongs to a parallel pair or a $2$-edge cut. Induction on the weighted ratio $B(G)/\bigl((15/14)^{\ex(G)/2}\sqrt{A(G)D(G)}\bigr)$ eliminates all parallel bundles and all edges without a series mate, reducing any minimal counterexample to the full $2$-subdivision $S(H)$ of a $4$-edge-connected multigraph $H$ of edge multiplicity at most two in which the four edges of every $4$-edge cut form a $4$-cycle. Around any vertex $v$ of $H$ of degree at most eight, the arbitrarily large exterior of $v$ enters local inequalities only through two finitely generated convex cones (for $A$ and $D$) and averaged principal minors of a positive-definite inverse-Laplacian quadratic form (for $B$), whose ratios are monotone by the theory of real stable polynomials. Fourteen exact rational star certificates (together with one redundant degree-four check), a degree-seven cut-growth bound, an eight-site matching bound, and a discharging transfer of $1/80$ along single edges then force the sum of expected spanning-tree degrees in $H$ to exceed $2|V(H)|-2$, a contradiction.
\end{abstract}

\section{Introduction}\label{sec:intro}

An orientation of a finite graph $G$ is \emph{acyclic} if it contains no directed cycle and \emph{totally cyclic} if every edge lies in a directed cycle. Call a finite multigraph \emph{admissible} if it has no loops and no bridges, and write $A(G)$, $D(G)$, and $B(G)$ for the numbers of acyclic orientations, totally cyclic orientations, and maximal spanning forests of $G$, respectively. In terms of the Tutte polynomial
\[
 T_N(X,Y)\ =\ \sum_{U\subseteq E(N)}(X-1)^{r(N)-r(U)}(Y-1)^{|U|-r(U)}
\]
of any finite graph or matroid $N$, classical evaluations of Stanley~\cite{Stanley73} and Las Vergnas~\cite{LasVergnas80} give $A(G)=T_G(2,0)$, $D(G)=T_G(0,2)$, and $B(G)=T_G(1,1)$, and all three invariants factor multiplicatively across connected components and $2$-connected blocks.

Merino and Welsh~\cite{MW} conjectured in 1999 that $\max\{A(G),D(G)\}\ge B(G)$ for every admissible graph $G$. Conde and Merino~\cite{CM} strengthened this to the multiplicative Merino--Welsh conjecture
\begin{equation}\label{eq:mw}
 A(G)\,D(G)\ \ge\ B(G)^2,
\end{equation}
which implies both the additive bound $(A+D)/2\ge B$ and the maximum bound by the arithmetic--geometric mean inequality. Neither orientation count suffices on its own: the complete graph $K_5$ satisfies $A(K_5)=120<125=B(K_5)$, whereas the triangle $C_3$ satisfies $D(C_3)=2<3=B(C_3)$. The constant $1$ in~\eqref{eq:mw} is best possible, because the digon $C_2$ (two parallel edges) has $(A,D,B)=(2,2,2)$ and achieves equality.

Our main theorem settles~\eqref{eq:mw} for every finite bridgeless simple graph, as well as for the full $2$-subdivision of every finite bridgeless multigraph. For any finite loopless multigraph $G$, define its \emph{parallel excess} $\ex(G)$ to be the sum of the sizes of its parallel edge classes minus the number of classes (equivalently, the fewest edges whose removal makes $G$ simple), so that $\ex(G)=0$ if and only if $G$ is simple.

\begin{theorem}\label{thm:main}
For every finite admissible multigraph $G$,
\begin{equation}\label{eq:weighted}
 B(G)^2\ \le\ \left(\frac{15}{14}\right)^{\ex(G)} A(G)\,D(G).
\end{equation}
In particular, $A(G)\,D(G)\ge B(G)^2$ holds for every finite bridgeless simple graph $G$.
\end{theorem}

Subdividing every edge of a finite bridgeless multigraph $H$ once produces its \emph{full $2$-subdivision} $S(H)$. Because each loop of $H$ becomes a digon block of $S(H)$, Theorem~\ref{thm:main} immediately yields the following corollary.

\begin{corollary}\label{cor:subdiv}
For every finite bridgeless multigraph $H$ (loops permitted), the full $2$-subdivision $S(H)$ satisfies $A(S(H))\,D(S(H))\ge B(S(H))^2$.
\end{corollary}

\begin{proof}
Deleting every loop of $H$ leaves a loopless bridgeless multigraph $J$ whose full $2$-subdivision $S(J)$ is a bridgeless simple graph, so $A(S(J))D(S(J))\ge B(S(J))^2$ by Theorem~\ref{thm:main}. Each loop of $H$ contributes a digon block $C_2$ to $S(H)$ satisfying $A(C_2)D(C_2)=B(C_2)^2=4$, and all three invariants factor multiplicatively over blocks.
\end{proof}

\paragraph{Context and prior work.}
For general matroids (where admissibility excludes loops and coloops), the conjecture is false. Beke, Cs\'aji, Csikv\'ari, and Pituk~\cite{BCCP} constructed counterexamples by parallel doubling of dense uniform matroids, showing that $T_M(x,0)T_M(0,x)\ge B(M)^2$ fails for all $0\le x<x_*$, where $x_*=2.22668\ldots$ is the largest real root of $x^3=9(x-1)$. Earlier, Jackson~\cite{Jackson} had proved the matroid inequality for $x\ge 3$, and Csikv\'ari~\cite{Csikvari} lowered this universal bound to $2.355$. Recent preprints~\cite{Liu,CX} establish $x_*$ as the sharp universal matroid threshold; see also~\cite{CJM}.

For graphs, the original maximum conjecture was proved in sparse and dense regimes by Thomassen~\cite{Thomassen} and for certain $3$-connected graphs by Lin~\cite{Lin}, while Noble and Royle~\cite{NR} proved the multiplicative form~\eqref{eq:mw} for all series--parallel graphs. Recent preprints establish~\eqref{eq:mw} for simple chordal graphs~\cite{XDX}, further sparse and dense ranges~\cite{Vali}, and matroids with controlled lattices of cyclic flats~\cite{KMM26}. Chen~\cite{Chen26} proved strict inequality $A(G)D(G)>B(G)^2$ for all admissible multigraphs of minimum degree at least three and, by planar duality, for all bridgeless simple planar graphs with at least one edge, together with the bound $A(G)D(G)\ge(16/17)^{\nu_2(G)}B(G)^2$ where $\nu_2(G)$ is the number of degree-two vertices. Applying this bound to one-vertex unions of copies of $G$, Chen also obtains~\eqref{eq:mw} for every connected admissible $G$ with $\nu_2(G)\le 2$.

In general, these results leave open nonplanar simple graphs with three or more vertices of degree two. A canonical example is the full $2$-subdivision $S(H)$ of a nonplanar multigraph such as $H=K_5$: every edge of $S(H)$ belongs to a $2$-edge cut (a \emph{series pair}), so deleting any edge creates a bridge and ordinary deletion--contraction stalls. More generally, if an edge $e$ of an admissible graph $G$ belongs to neither a parallel pair nor a series pair, then both $G\del e$ and $G/e$ remain admissible and Cauchy--Schwarz combines their inequalities directly into~\eqref{eq:mw}. The entire obstruction to induction therefore resides in graphs where every edge has a parallel mate or a series mate.

\paragraph{Why we weight by the parallel excess.}
Simple graphs are not closed under contraction: contracting a single edge $e=uv$ identifies any common neighbors of $u$ and $v$, creating parallel pairs and leaving the simple class. We therefore prove~\eqref{eq:weighted} across all admissible multigraphs, allowing a relaxation factor $q=15/14$ for each excess parallel edge. This parameter $q$ must meet two competing constraints in the reduction of Section~\ref{sec:reduction}. First, $q$ must be large enough ($q>17/16$) that a parallel pair can be eliminated by comparing $G$ against the equal-size graph obtained by replacing that parallel pair with a path of length two (which has one fewer excess parallel edge). Second, $q$ must be small enough ($q<8-4\sqrt{3}\approx 1.0718$) that when an unpaired edge $e=uv$ has $k\ge 1$ common neighbors, the factor $q^k$ incurred by the $k$ new parallel edges in $G/e$ is overcome by the accompanying gaps $A(G\del e)\ge(1+k)A(G/e)$ and $k B(G/e)\le 2 B(G\del e)$ (Lemma~\ref{lem:common}). For $q=15/14$, every parallel bundle and every edge without a series mate is ruled out, and compressing maximal series classes reduces any minimal counterexample to $S(H)$ for a $4$-edge-connected core $H$ of edge multiplicity at most two.

\paragraph{Overview of the proof.}
Let $\mu_v$ denote the expected degree of a vertex $v$ in a uniformly random spanning tree of the core $H$, so that $\sum_{v\in V(H)}\mu_v=2|V(H)|-2$. Section~\ref{sec:cuts} bounds each edge selection probability $p_e$ in terms of the size of cuts through $e$ and proves that the four edges of every $4$-edge cut of $H$ form a $4$-cycle; in particular, $H$ has minimum degree at least $5$, and deleting any vertex of degree at most $8$ leaves a connected bridgeless exterior except in one $4+4$ bridge case at degree $8$ where $\mu_v>2.1192$.

Section~\ref{sec:stars} fixes a vertex $v$ of degree at most $8$ in $H$ and analyzes local replacements on the star at $v$. Although the graph $F$ outside the star can be arbitrarily large, it affects local comparisons only through its orbit-averaged counts indexed by set partitions of the neighbors of $v$. On the $A$- and $D$-axes, simultaneous edge expansion places these vectors inside finitely generated convex cones of small simple graphs and small labeled trees (Lemma~\ref{lem:cones}); on the $B$-axis, Kirchhoff's matrix-tree theorem writes them in terms of averaged principal minors of a positive-definite inverse-Laplacian quadratic form $\Omega$, whose successive ratios are monotone by multivariate stability~\cite{Branden07,BB09,Wagner11} (Lemma~\ref{lem:monotone}). Fourteen exact rational decision-tree certificates (plus a redundant degree-$4$ check) then exclude degrees $5$ and $6$, prove $\mu_v>2$ at every degree-$7$ vertex with a repeated neighbor, and prove $\mu_v>2+n_S/80$ at every degree-$8$ vertex with a repeated neighbor and $n_S$ single-edge neighbors (Proposition~\ref{prop:stars}).

Section~\ref{sec:discharging} handles vertices of degree $7$ and $8$ whose neighbors are all distinct. At degree $8$, comparing against a uniform $4$-matching proves $\mu_v>2+8/80$ (Proposition~\ref{prop:eight}). At degree $7$, if $k$ neighbors of $v$ have degree at least $8$, the remaining $7-k$ neighbors have degree $6$ in $H-v$, supplying enough cut growth on the $D$-axis to prove $\mu_v>2-k/80$ (Proposition~\ref{prop:seven}). Finally, every vertex of degree $9$ or at least $10$ has single-edge probabilities strictly exceeding $2/9+1/80$ on edges to degree-$7$ neighbors (and $2/9$ otherwise) or $2/10+1/80$ on every edge. Transferring charge $1/80$ along each single edge from vertices of degree at least $8$ to distinct-neighbor degree-$7$ vertices brings every vertex's charge strictly above $2$, contradicting $\sum_{v\in V(H)}\mu_v=2|V(H)|-2$.

\paragraph{Scope and verification.}
The unweighted inequality~\eqref{eq:mw} remains open for general multigraphs with parallel edges, and we do not pursue sharp separation constants (such as $4/3$) for simple graphs here. Our proof does not use Chen's theorem~\cite{Chen26}; apart from standard facts on matroid series extensions~\cite{Oxley} and real stable polynomials~\cite{Branden07,BB09,Wagner11}, it is self-contained up to a finite exact rational verification described in Section~\ref{sec:verification} and carried out by two separately written Python programs. Table~\ref{tab:notation} collects the principal symbols used throughout the paper.

\begin{table}[ht]
\centering
\small
\begin{tabular}{@{}ll@{}}
\toprule
Symbol & Meaning \\
\midrule
$A(G), D(G), B(G)$ & $T_G(2,0)$ (acyclic), $T_G(0,2)$ (totally cyclic), $T_G(1,1)$ (spanning forests) \\
$\ex(G)$, $q=15/14$, $W(G)$ & Parallel excess, weight base, normalized ratio $B/(q^{\ex/2}\sqrt{AD})$ \\
$H$, $S(H)$, $F$ & Compressed core multigraph, its full $2$-subdivision, and exterior graph \\
$p_e$, $\mu_v$ & Uniform spanning-tree probability of $e\in E(H)$, expected degree $\sum_{e\ni v}p_e$ \\
$\typ C, \typ S, \typ T$; $n_T, n_S, n$ & Contraction, single-path, double-path arms; site counts ($n=n_T+n_S$) \\
$\Omega$, $m_I$, $N_I$, $y_I$ & Inverse-Laplacian form on site space, mean minors by tag $I$, weights \\
$a_{[i]}, d_{[i]}, \varphi_m^{(n)}$ & Single-color orbit averages on block sizes, $m$-matching spanning-tree row \\
\bottomrule
\end{tabular}
\caption{Principal notation used in Sections~\ref{sec:reduction}--\ref{sec:discharging}.}\label{tab:notation}
\end{table}

\section{Counting rules and reduction to full \texorpdfstring{$2$-subdivisions}{2-subdivisions}}\label{sec:reduction}

All graphs and matroids are finite. In a graph $G=(V,E)$, the rank $r(U)$ of an edge set $U\subseteq E$ is $|V|$ minus the number of connected components of $(V,U)$, counting isolated vertices; thus $B(G)=T_G(1,1)$ counts maximal spanning forests, and $T_G$ factors multiplicatively over connected components and $2$-connected blocks. For any matroid $N$ and any ordinary element $e$ (neither a loop nor a coloop), deletion and contraction satisfy $T_N=T_{N\del e}+T_{N/e}$; a loop multiplies $T_N$ by $Y$, a coloop multiplies $T_N$ by $X$, and matroid duality satisfies $T_{N^*}(X,Y)=T_N(Y,X)$. By induction on $|E(N)|$, every coefficient of $T_N$ is nonnegative. Deleting down to a basis yields $A(N)\ge 2^{r(N)}>0$ for every loopless $N$, and duality yields $D(N)>0$ for every coloopless $N$.

\subsection{Basic counting rules and local inequalities}\label{subsec:rules}

For a cycle $C_j$ or a parallel bundle $K_2^{(j)}$ of $j\ge 2$ edges, deletion--contraction gives
\[
 (A,D,B)(C_j)=(2^j-2,\,2,\,j),\qquad (A,D,B)(K_2^{(j)})=(2,\,2^j-2,\,j),
\]
so $A\,D=2(2^j-2)\ge j^2=B^2$ for every $j\ge 2$, with equality only at the digon $C_2=K_2^{(2)}$.

On the acyclic axis, $A(G)$ counts acyclic orientations of $G$: an ordinary edge $e$ extends an acyclic orientation of $G\del e$ in one direction when its endpoints are linked by a directed path and in both directions otherwise, the latter corresponding bijectively to acyclic orientations of $G/e$; a bridge doubles the count and a loop kills it. Identifying two vertices in $G$ cannot increase $A$, because every acyclic orientation of the quotient lifts to an acyclic orientation of $G$.

The first lemma quantifies how a small circuit bounds $A$ under contraction and, dually, how a small separating cut forces $D$ to grow under vertex identification.

\begin{lemma}[Circuit and cut bounds]\label{lem:cut}
\leavevmode
\begin{enumerate}
\item[(a)] Let $e$ be a nonloop element lying in a circuit of size at most $j\ge 2$ of a matroid $N$. Then
\[
 A(N/e)\ \le\ (1-2^{2-j})\,A(N\del e).
\]
\item[(b)] Let $F$ be a connected graph with distinct vertices $u,v$ separated by an edge cut of size $h\ge 1$. Write $F/uv$ for the graph obtained by identifying $u$ and $v$ while retaining all edges. Then
\begin{equation}\label{eq:cut}
 D(F)\ \le\ (1-2^{1-h})\,D(F/uv).
\end{equation}
In particular, identifying two vertices in a connected graph cannot decrease $D$.
\end{enumerate}
\end{lemma}

\begin{proof}
(a) We induct on $|E(N)|$. Let $C$ be a circuit of size $c\le j$ containing $e$. If $N$ has a loop, then both sides vanish. If $e$ has a parallel mate, then $N/e$ has a loop and $A(N/e)=0\le(1-2^{2-j})A(N\del e)$. Suppose next that $E(N)=C$, so $N$ is a single circuit of size $c\ge 3$. Then $A(N/e)=2^{c-1}-2$ and $A(N\del e)=2^{c-1}$, giving $A(N/e)=(1-2^{2-c})A(N\del e)\le(1-2^{2-j})A(N\del e)$.

If there exists an element $g\in E(N)\setminus C$, we expand at $g$ on both sides. When $g$ is a coloop of $N$, it remains a coloop in both $N/e$ and $N\del e$, contributing a common factor $2$, and the claim follows by induction on $N\del g$. Otherwise $g$ is ordinary in $N$. Because $C\setminus\{e\}$ spans $e$ without using $g$, deleting $e$ leaves $g$ ordinary in $N\del e$. Because $g$ is not parallel to $e$, contracting $e$ does not turn $g$ into a loop, and contraction never creates a coloop, so $g$ is also ordinary in $N/e$. Thus
\[
 A(N/e)=A(N\del g/e)+A(N/g/e),\qquad A(N\del e)=A(N\del g\del e)+A(N/g\del e).
\]
In $N\del g$, the set $C$ remains a circuit of size $c\le j$ through $e$. In $N/g$, the element $e$ is not a loop (as $g$ is not parallel to $e$) and $C\setminus\{e\}$ still spans $e$, so $e$ belongs to a circuit of size $c'\le c\le j$. Applying the induction hypothesis to $N\del g$ and $N/g$ and adding completes the proof of~(a).

(b) Adjoin a new edge $e=uv$ to $F$ to form $F+e$. The $h$-edge cut together with $e$ contains a bond (minimal edge cut) of size $c\le h+1$ containing $e$. In the dual matroid $N=M(F+e)^*$, the element $e$ is not a loop (since $F$ is connected, $e$ is not a bridge of $F+e$) and lies in a circuit of size $c\le h+1$. Since $A(N/e)=D(F)$ and $A(N\del e)=D(F/uv)$, applying~(a) with $j=h+1$ yields~\eqref{eq:cut}.
\end{proof}

Throughout Sections~\ref{sec:reduction} and~\ref{sec:cuts}, when a graph is built from a connected exterior $F$ with distinct terminals $u,v$, we abbreviate
\[
 (a,d,s_0)=(A,D,B)(F),\qquad (a',d',s_1)=(A,D,B)(F/uv).
\]
Grouping subsets in the Tutte rank sum according to whether the added edges connect $u$ to $v$ gives two standard link formulas: attaching a parallel bundle of $j\ge 1$ edges between $u$ and $v$ yields
\[
 \bigl(a+a',\ d+(2^j-1)d',\ s_0+j s_1\bigr),
\]
whereas attaching a path of $j\ge 1$ edges between $u$ and $v$ (with $j-1$ new internal vertices) yields
\[
 \bigl((2^j-1)a+a',\ d+d',\ j s_0+s_1\bigr).
\]
Indeed, for the bundle, nonempty selections contribute $\sum_{i=1}^j\binom{j}{i}(-1)^{i-1}=1$ on $A$, $\sum_{i=1}^j\binom{j}{i}=2^j-1$ on $D$, and $j$ singletons on $B$. For the path, incomplete selections of $i<j$ edges form forests contributing $\sum_{i=0}^{j-1}\binom{j}{i}=2^j-1$ on $A$, $\sum_{i=0}^{j-1}\binom{j}{i}(-1)^{j-1-i}=1$ on $D$, and $j$ choices of $i=j-1$ edges on $B$.

When $u$ and $v$ share $k$ common neighbors in $F$, identifying $u$ with $v$ creates $k$ new pairs of parallel edges, raising the parallel excess by $k$. The next lemma shows that those same $k$ common neighbors simultaneously force a large ratio $a/a'$ and bound $s_1/s_0$ from above.

\begin{lemma}[Common-neighbor bounds]\label{lem:common}
Suppose distinct terminals $u$ and $v$ have $k\ge 0$ distinct common neighbors $w_1,\dots,w_k$ in a connected graph $F$. Then
\begin{equation}\label{eq:common}
 a\ \ge\ (1+k)\,a',\qquad k\,s_1\ \le\ 2\,s_0.
\end{equation}
\end{lemma}

\begin{proof}
For the first inequality, mark $u$, $v$, and their $k$ common neighbors $w_1,\dots,w_k$. Repeatedly expand any edge having at least one unmarked endpoint simultaneously in $A(F)$ and $A(F/uv)$ by deletion and contraction; note that $A(N)=A(N\del e)+A(N/e)$ remains valid when $e$ is a bridge, since both minors then have equal acyclic counts. Any loop kills both sides and any direct $uv$-edge kills $a'=A(F/uv)$. No contraction merges two marked vertices, and isolated unmarked vertices may be discarded. The $2k$ edges $uw_i$ and $vw_i$ join marked vertices, so every surviving leaf contains all $2k$ of them. Once all surviving edges join marked vertices, suppress parallel copies without changing $A$.

Fix any acyclic orientation $\sigma$ of the induced subgraph on $\{w_1,\dots,w_k\}$, and consider its reachability partial order. In any acyclic orientation of the quotient extending $\sigma$, the common neighbors with edges directed into the merged vertex must form an order ideal $L$ of this poset (otherwise a directed path would close a cycle through the merged vertex). Conversely, in the unmerged graph, any pair $(L_u,L_v)$ of nested order ideals ($L_u\subseteq L_v$ or $L_v\subseteq L_u$) defines an acyclic orientation: no directed cycle can visit a single terminal by the ideal property, and a cycle visiting both $u$ and $v$ would require both a neighbor in $L_v\setminus L_u$ and a neighbor in $L_u\setminus L_v$. Fixing $L_u$ and selecting a maximal chain of order ideals containing $L_u$ yields $k+1$ nested partners $L_v$, proving $a\ge(1+k)a'$.

For the second inequality, every spanning tree of $F/uv$ lifts to a $2$-component spanning forest of $F$ separating $u$ from $v$. Each of the $k$ two-edge paths $u$--$w_i$--$v$ contributes one edge crossing between the two components, producing a spanning tree of $F$. Conversely, any spanning tree of $F$ arises from at most two such pairs, because the added edge must be either the first or the last edge along the unique $u$--$v$ path of the tree. Counting pairs gives $k s_1\le 2 s_0$.
\end{proof}

\subsection{Weighted parallel-excess reduction to \texorpdfstring{$S(H)$}{S(H)}}\label{subsec:reduction}

Fix $q=15/14$, and for every admissible multigraph $G$ define the normalized ratio
\[
 W(G)\ :=\ \frac{B(G)}{q^{\ex(G)/2}\sqrt{A(G)\,D(G)}}.
\]
Suppose toward a contradiction that Theorem~\ref{thm:main} fails. Choose a counterexample $G$ with $W(G)>1$ having the fewest edges, and among all counterexamples with that minimum number of edges, choose one maximizing $W(G)$. (This maximum exists because there are only finitely many multigraphs without isolated vertices on a fixed number of edges.) Because $W$ is multiplicative across connected components and $2$-connected blocks, and isolated vertices do not affect $(A,D,B)$ or $\ex(G)$, the graph $G$ is a single $2$-connected block. Cycles and single parallel bundles were already settled in Section~\ref{subsec:rules}.

Many reduction steps bound $W(G)^2$ by a rational function of $R=a/a'$ and $Z=d'/d$ over a quadrant $R\ge R_0$, $Z\ge Z_0$. The following monotonicity lemma reduces each quadrant check to an exact rational inequality at the corner $(R_0,Z_0)$.

\begin{lemma}[Corner lemma]\label{lem:corner}
Let $\alpha,\beta,\ell,c,R_0,Z_0>0$ satisfy $\ell\le\alpha^2 c R_0 Z_0$ and $c\le\beta^2 \ell R_0 Z_0$. Then for all $R\ge R_0$ and $Z\ge Z_0$,
\[
 \Phi(R,Z)\ :=\ \frac{(\sqrt{\ell R}+\sqrt{c Z})^2}{(\alpha R+1)(1+\beta Z)}\ \le\ \Phi(R_0,Z_0).
\]
Moreover, $\Phi(R_0,Z_0)<1$ if and only if $h_0:=(\alpha R_0+1)(1+\beta Z_0)-\ell R_0-c Z_0>0$ and $h_0^2>4\ell c R_0 Z_0$.
\end{lemma}

\begin{proof}
Logarithmic differentiation yields
\[
 \frac{\partial\log\Phi}{\partial R}\ =\ \frac{\sqrt{\ell}-\alpha\sqrt{c R Z}}{(\sqrt{\ell R}+\sqrt{c Z})(\alpha R+1)\sqrt{R}}\ \le\ 0
\]
for all $R\ge R_0$, $Z\ge Z_0$ whenever $\ell\le\alpha^2 c R_0 Z_0$, and symmetrically $\partial\log\Phi/\partial Z\le 0$ whenever $c\le\beta^2\ell R_0 Z_0$. Finally, $\Phi(R_0,Z_0)<1$ rearranges directly to $2\sqrt{\ell c R_0 Z_0}<h_0$, which is equivalent to $h_0>0$ and $h_0^2>4\ell c R_0 Z_0$.
\end{proof}

We now show that $G$ contains no parallel bundle of size $j\ge 2$ and no edge without a series mate. Delete a whole maximal parallel bundle of size $j\ge 1$ between distinct vertices $u$ and $v$ of $G$ to form the exterior $F$. Because $G$ is $2$-connected and is not a single bundle, $F$ is connected and contains no direct $uv$-edge. Let $k$ be the number of common neighbors of $u$ and $v$ in $F$, and write $(a,d,s_0)=(A,D,B)(F)$ and $(a',d',s_1)=(A,D,B)(F/uv)$. Removing the bundle lowers the parallel excess to $\ex(F)=\ex(G)-j+1$, while identifying $u$ with $v$ merges $k$ pairs of parallel classes and produces $\ex(F/uv)=\ex(G)-j+1+k$. Furthermore, any bridge $g$ of $F/uv$ would be a bridge of $F$ not separating $u$ from $v$, hence a bridge of $G$, impossible; and $F/uv$ has no loop because $F$ has no $uv$-edge. Thus $F/uv$ is admissible, so $a'>0$, $d'>0$, and $d'\ge d$ by Lemma~\ref{lem:cut}(b). Whenever $d>0$, set $R=a/a'$ and $Z=d'/d\ge 1$; Lemma~\ref{lem:common} gives $R\ge 1+k$ and $k s_1\le 2 s_0$.

We analyze all cases by bundle size $j$ and common-neighbor count $k$. Every finite rational check in this section is verified in exact arithmetic by routine \file{scalar} of \file{verify_simple_graphs.py} (Section~\ref{sec:verification}).

\begin{itemize}
\item \emph{Case $j=1$, no series mate.} Recall that a series pair in a bridgeless graph is a $2$-edge cut; hence $F$ is bridgeless ($d>0$), and both $F$ and $F/uv$ are smaller admissible graphs satisfying $s_0\le q^{\ex(G)/2}\sqrt{ad}$ and $s_1\le q^{(\ex(G)+k)/2}\sqrt{a'd'}$. If $k=0$, Cauchy--Schwarz on $s_0+s_1$ immediately gives $W(G)\le 1$. If $1\le k\le 5$, dividing $(s_0+s_1)^2$ by $q^{\ex(G)}(a+a')(d+d')$ bounds $W(G)^2\le\Phi(R,Z)$ with $(\alpha,\beta,\ell,c,R_0,Z_0)=(1,1,1,q^k,1+k,1)$, which is strictly less than $1$ by Lemma~\ref{lem:corner} (verified in \file{scalar}; the tightest margin is $h_0^2/(4\ell c R_0 Z_0)=1681/1680$ at $k=1$). If $k\ge 6$, then $s_1\le s_0/3$, so $B(G)=s_0+s_1\le\frac{4}{3}s_0$, whereas $A(G)D(G)=(a+a')(d+d')\ge 2ad$ (since $d'\ge d$), contradicting $W(G)>1$ because $(4/3)^2<2$.

\item \emph{Case $j\ge 4$.} Delete two edges from the bundle to form $G'$. At least two parallel edges between $u$ and $v$ remain, so every cycle using a deleted edge has a copy through a remaining edge, and $G'$ is a smaller admissible graph with $\ex(G')=\ex(G)-2$. Comparing link counts gives $A(G')=A(G)$, $D(G)/D(G')=(d+(2^j-1)d')/(d+(2^{j-2}-1)d')\ge 4$ (as $d'\ge d$), and $B(G)/B(G')=(s_0+js_1)/(s_0+(j-2)s_1)\le j/(j-2)\le 2$. Hence $W(G)\le q^{-1}W(G')<1$, a contradiction.

\item \emph{Case $j=3$ and $d=0$.} Delete one edge from the bundle to obtain a smaller admissible graph $G'$ with $\ex(G')=\ex(G)-1$, $A(G')=A(G)$, $D(G)/D(G')=7/3$, and $B(G)/B(G')\le 3/2$. Because $(3/2)^2<7/3$, this gives $W(G)<q^{-1/2}W(G')<1$, a contradiction.

\item \emph{Case $j\in\{2,3\}$ and $k\ge 5$.} A bridge of $F$ that did not separate $u$ from $v$ would be a bridge of $G$, and no single edge can separate $u$ from $v$ because $F$ has at least two edge-disjoint $u$--$v$ paths through common neighbors; hence $F$ has no bridge ($d>0$). By Lemma~\ref{lem:common}, $s_1\le\frac{2}{5}s_0$, so $B(G)=s_0+j s_1\le(1+\frac{2j}{5})s_0$, whereas $A(G)D(G)=(a+a')(d+(2^j-1)d')\ge 2^j ad$ and $\ex(F)=\ex(G)-j+1$. Since $(1+2j/5)^2<2^j$ for $j\in\{2,3\}$ ($3.24<4$ and $4.84<8$), we get $W(G)<q^{-(j-1)/2}W(F)\le 1$, a contradiction.

\item \emph{Case $j=3$, $d>0$, and $k\le 4$.} Minimality gives $s_0\le q^{(\ex(G)-2)/2}\sqrt{ad}$ and $s_1\le q^{(\ex(G)+k-2)/2}\sqrt{a'd'}$, so $W(G)^2\le\Phi(R,Z)$ with $(\alpha,\beta,\ell,c,R_0,Z_0)=(1,7,q^{-2},9q^{k-2},1+k,1)$, which is strictly less than $1$ by Lemma~\ref{lem:corner} (verified in \file{scalar}).

\item \emph{Case $j=2$ and $k\le 4$.} This is the only step in the entire paper that uses the extremality of $W(G)$ at equal edge count (allowing $d=0$). Let $G_{\typ S}$ be obtained from $G$ by replacing the parallel pair $uv$ with a path of length $2$ through a new degree-$2$ vertex. Then $G_{\typ S}$ is admissible (even when $d=0$), has the same number of edges as $G$, and has parallel excess $\ex(G)-1$. Set
\[
 \tau_S\ =\ \frac{1}{4q},\qquad \tau_C\ =\ 2+k-\frac{4+3k}{4q}.
\]
Because $a\ge(1+k)a'$ and $1-\frac{3}{4q}>0$, a direct identity gives
\[
 (a+a')-\tau_S(3a+a')-\tau_C a'\ =\ \left(1-\frac{3}{4q}\right)\bigl(a-(1+k)a'\bigr)\ \ge\ 0,
\]
while $(d+d')+2d'=d+3d'$. Routine \file{scalar} checks that $8\tau_C>9q^{k-1}$ for every $0\le k\le 4$ (the tightest case is $k=0$, where $128/15>126/15$). By extremality of $W(G)$ on $G_{\typ S}$,
\begin{align*}
 \frac{2s_0+s_1}{2}\ &\le\ \frac{1}{2}W(G)\,q^{(\ex(G)-1)/2}\sqrt{(3a+a')(d+d')}\\
 &=\ W(G)\,q^{\ex(G)/2}\sqrt{\tau_S(3a+a')(d+d')},
\end{align*}
while minimality on the smaller graph $F/uv$ (with excess $\ex(G)-1+k$) gives
\[
 \frac{3s_1}{2}\ \le\ \frac{3}{2}q^{(\ex(G)-1+k)/2}\sqrt{a'd'}\ <\ W(G)\,q^{\ex(G)/2}\sqrt{2\tau_C a'd'}.
\]
Adding the two inequalities and applying Cauchy--Schwarz yields
\begin{align*}
 B(G)\ =\ s_0+2s_1\ &<\ W(G)\,q^{\ex(G)/2}\sqrt{\bigl(\tau_S(3a+a')+\tau_C a'\bigr)(d+3d')}\\
 &\le\ W(G)\,q^{\ex(G)/2}\sqrt{A(G)\,D(G)},
\end{align*}
contradicting the definition of $W(G)$.
\end{itemize}

\begin{remark}\label{rem:q-window}
In the scalar tests above, $8\tau_C>9/q$ at $j=2,k=0$ requires $q>17/16$, while the corner condition $(4-q)^2>8q$ at $j=1,k=1$ requires $q<8-4\sqrt{3}\approx 1.0718$. Our parameter $q=15/14\approx 1.0714$ lies inside this open interval, near its upper end.
\end{remark}

We have proved that $G$ is \emph{simple} ($\ex(G)=0$) and that every edge of $G$ has a series mate. In a $2$-connected graph, the relation ``equal or forming a $2$-edge cut'' is an equivalence relation (two edges form a $2$-edge cut if and only if every cycle contains both or neither), partitioning $E(G)$ into maximal \emph{series classes}. Every series class $C$ of size $j\ge 2$ is a forest (a cycle inside $C$ would exhaust the entire block $G$). Contracting all but one representative edge $e_C\in C$ yields a graph in which $e_C$ is ordinary, and replacing $e_C$ by a path of length $j$ recovers the cycle matroid of $G$~\cite[Section~5.4]{Oxley}; compressing all series classes simultaneously has the same effect because every cycle is a union of series classes.

We next rule out series classes of size $j\ge 3$. Suppose a series class $C$ has size $j\ge 3$. Contracting one edge of $C$ leaves a smaller simple admissible graph (a triangle through $C$ would contain all of $C$ and exhaust the block). Removing all of $C$ also leaves an admissible graph $G\del C$: if $e'$ were a bridge of a component of $G\del C$, then $e'$ together with some subset of $C$ would form a cut $K'$ of $G$; any cycle through $e'$ meets $K'$ in an even number of edges and therefore contains an edge of $C$ (hence all of $C$), so $|K'\cap C|$ is odd and conversely every cycle through $C$ must contain $e'$, contradicting maximality of $C$. Moreover, the deletion exterior in the path formula for $C$ has the same cycle matroid as $G\del C$, since every circuit meeting $C$ uses all of $C$. Writing $(a,d,s_0)$ and $(a',d',s_1)$ for the compressed exterior and its contraction across $e_C$:
\begin{itemize}
\item If $j\ge 4$, contracting one edge of $C$ decreases $A$ by a factor $((2^j-1)a+a')/((2^{j-1}-1)a+a')\ge 2$ (as $a\ge a'$), preserves $D$, and decreases $B$ by a factor at most $j/(j-1)\le 4/3$, contradicting minimality since $(4/3)^2<2$.
\item If $j=3$ and $s_1/s_0\ge 1/2$, contracting one edge of $C$ decreases $A$ by at least $(7a+a')/(3a+a')\ge 2$, preserves $D$, and decreases $B$ by $(3s_0+s_1)/(2s_0+s_1)\le 7/5$, contradicting minimality since $(7/5)^2<2$.
\item If $j=3$ and $s_1/s_0<1/2$, removing all of $C$ gives $A(G)D(G)=(7a+a')(d+d')\ge 14ad$ (as $a'\ge 0$ and $d'\ge d$) and $B(G)=3s_0+s_1<\frac{7}{2}s_0$, contradicting minimality since $(7/2)^2<14$.
\end{itemize}

Hence every maximal series class of $G$ has size $2$. Compressing all series classes simultaneously produces a loopless $2$-connected multigraph $H$ with no $2$-edge cut (a loop of $H$ would give a digon block of $G$, and a $2$-edge cut of $H$ would merge two series pairs into a class of size $4$). Subdividing each edge of $H$ once produces the full $2$-subdivision $S(H)$. From this point onward we work with $S(H)$ in place of $G$: the two graphs have the same cycle matroid, the same number of edges, zero parallel excess, and identical values of $(A,D,B)$, so every admissible simple graph with fewer edges than $S(H)$ satisfies $B^2\le A\,D$. Whenever a later comparison creates a loop in a core graph, subdividing that loop contributes a digon block with $B^2/(AD)=1$, which may be deleted without changing the product ratio.

\section{Core connectivity, edge probabilities, and four-edge cuts}\label{sec:cuts}

Throughout Sections~\ref{sec:cuts}--\ref{sec:discharging}, $S(H)$ is the minimal simple counterexample produced in Section~\ref{sec:reduction}, where $H$ is a loopless $2$-connected multigraph with no $2$-edge cut. Deleting the $2$-edge path of a core edge $e=uv$ (together with its degree-$2$ middle vertex) leaves the exterior $F=S(H-e)$, with counts $(a,d,s_0)=(A,D,B)(F)$ and $(a',d',s_1)=(A,D,B)(F/uv)$. Because $H$ has no $2$-edge cut, both $H-e$ and $H/e$ are bridgeless; erasing any digon blocks from loops of $H/e$ leaves smaller admissible simple graphs. By minimality of $S(H)$, we have $s_0^2\le ad$, $s_1^2\le a'd'$, and $d>0$, while $(A,D,B)(S(H))=(3a+a',\,d+d',\,2s_0+s_1)$.

If $e$ lay in a $3$-edge cut of $H$, the remaining two paths would form a $2$-edge cut separating $u$ from $v$ in $F$, forcing $Z=d'/d\ge 2$ by Lemma~\ref{lem:cut}(b). If $e$ had multiplicity at least $3$ in $H$, then $u$ and $v$ would share at least two common middle-vertex neighbors in $F$, forcing $R=a/a'\ge 3$ by Lemma~\ref{lem:common}. Applying Lemma~\ref{lem:corner} with $(\alpha,\beta,\ell,c)=(3,1,4,1)$ excludes both $(R_0,Z_0)=(1,2)$ (margin $9/8$) and $(R_0,Z_0)=(3,1)$ (margin $49/48$). Thus \emph{$H$ is $4$-edge-connected and has edge multiplicity at most $2$}.

For each edge $e\in E(H)$, define
\[
 p_e\ :=\ \frac{s_1}{2s_0+s_1}.
\]
In a uniformly random spanning tree of $S(H)$, the quantity $p_e$ is the probability that both halves of the subdivided path of $e$ are selected. The core edges whose paths are fully selected form a spanning tree of $H$, and every spanning tree of $H$ has exactly $2^{|E(H)|-(|V(H)|-1)}$ lifts to $S(H)$ (each non-tree path contributes one of its two halves). Therefore $p_e$ is equally the probability that $e$ belongs to a uniformly random spanning tree of $H$. Setting $\mu_v:=\sum_{e\ni v}p_e$ gives the global identity
\begin{equation}\label{eq:sum-mu}
 \sum_{v\in V(H)}\mu_v\ =\ 2\,|V(H)|-2.
\end{equation}

Because $S(H)$ is a counterexample, $(2s_0+s_1)^2>(3a+a')(d+d')$. Substituting $a\ge s_0^2/d$, $a'\ge s_1^2/d'$ on the first axis and $d\ge s_0^2/a$, $d'\ge s_1^2/a'$ on the second yields two strict inequalities for $p=p_e$:
\begin{equation}\label{eq:pe-bounds}
 (1+Z)\!\left(\frac{3}{4}(1-p)^2+\frac{p^2}{Z}\right)\ <\ 1,\qquad
 \left(\frac{3}{4}+\frac{1}{4R}\right)(1-p)^2+(3R+1)p^2\ <\ 1.
\end{equation}
On the second inequality, for $R\ge R_0$, the left-hand side is nondecreasing in $R$ whenever $12R_0^2 p^2\ge (1-p)^2$, and nondecreasing in $p$ past its quadratic minimum. Taking $R_0=1$ excludes $p_e\ge 2/5$; if $e$ belongs to a parallel pair in $H$, then $u$ and $v$ share a middle-vertex neighbor in $F$, so $R\ge 2$ by Lemma~\ref{lem:common}, excluding $p_e\ge 7/25$.

On the first inequality of~\eqref{eq:pe-bounds}, the derivative with respect to $p$ is $(1+Z)\bigl(-\frac{3}{2}(1-p)+\frac{2p}{Z}\bigr)$, which is negative whenever $p<3Z/(4+3Z)$; since $Z\ge 1$, this threshold is at least $3/7>2/5$, so the left-hand side strictly decreases in $p$ on $(0,2/5]$. Its derivative in $Z$ is $\frac{3}{4}(1-p)^2-p^2/Z^2>0$ for all $Z\ge 1$ and $p\le 2/5$. Whenever $e$ lies in an edge cut of $H$ of size $h$, the remaining $h-1$ paths separate $u$ from $v$ in $F$, so Lemma~\ref{lem:cut}(b) implies
\[
 Z\ \ge\ \frac{2^{h-2}}{2^{h-2}-1}.
\]
Evaluating the first inequality of~\eqref{eq:pe-bounds} at this bound (and at $Z=1$ unrestricted) in \file{scalar} yields the strict lower bounds below (each entry is sharp to $10^{-4}$):
\begin{center}
\begin{tabular}{@{}lcccccc@{}}
\toprule
Cut size $h$ through $e$ & $4$ & $5$ & $6$ & $7$ & $8$ & unrestricted \\
\midrule
Strict lower bound on $10^4 p_e$ & $3110$ & $2649$ & $2448$ & $2355$ & $2309$ & $2265$ \\
\bottomrule
\end{tabular}
\end{center}
Because $0.3110>7/25=0.28$, \emph{no $4$-edge cut of $H$ contains an edge of a parallel pair}.

Next we classify all $4$-edge cuts of $H$ so that deleting a low-degree vertex leaves a bridgeless exterior.

\begin{lemma}[Classification of four-edge cuts]\label{lem:cut4}
The four edges of every $4$-edge cut of $H$ form a $4$-cycle in $H$. In particular, $\delta(H)\ge 5$. Moreover, if $v\in V(H)$ has degree $\deg(v)\le 8$, then $H-v$ is connected and bridgeless, except possibly when $\deg(v)=8$ and $H-v$ has a bridge splitting the star of $v$ into $4+4$, in which case $\mu_v>2.1192>2+8/80$.
\end{lemma}

\begin{proof}
Let $K$ be any $4$-edge cut of $H$. Because $H$ is $4$-edge-connected, deleting $K$ leaves two connected shores, each bridgeless (a bridge inside a shore would yield a cut of size at most $3$ on whichever subshore carries at most two endpoints of $K$). Since no edge of $K$ belongs to a parallel pair, the bipartite crossing graph formed by $K$ is simple.

Suppose toward a contradiction that $K$ is a forest. For each $i\in\{1,2,3,4\}$, let $a_i,d_i,b_i$ be the averages of $(A,D,B)$ over the $\binom{4}{i}$ graphs obtained from the two subdivided shores by identifying the endpoints of $i$ edges of $K$. For $i=1$, the result is a one-point union of the two shores; a one-point union has the same cycle matroid as the disjoint union, so $(a_1,d_1,b_1)$ equals the product of the counts of the two admissible shores, and in particular $a_1>0$ and $b_1>0$. Because $K$ is a forest, each further identification merges two distinct vertices of a connected graph; hence $a_1\ge a_2\ge a_3\ge a_4\ge 0$, $0\le d_1\le d_2\le d_3\le d_4$ by Lemma~\ref{lem:cut}(b), and $b_i\ge 0$. Grouping the Tutte rank sum of $S(H)$ by the set of completely selected paths of $K$, each subset of $i\ge 1$ selected paths contributes $(3^{4-i},1,2^{4-i})$ at coordinate $i$, while the empty set leaves one extra component and contributes $(81,-1,0)$ times the counts of the disjoint union (coordinate $1$). Hence $(A,D,B)(S(H))$ are the inner products with the rows
\[
 (189,54,12,1),\qquad (3,6,4,1),\qquad (32,24,8,1)
\]
acting on coordinates $i=1,2,3,4$. For each $r\in\{0,1,2,3\}$, form a uniform average of comparison graphs by contracting one edge of $K$ and restoring $r$ of the remaining three paths; each comparison is smaller, simple, and admissible (the contracted pivot joins the two bridgeless shores at a cut vertex, every restored path closes a cycle, and no restored path becomes a digon because no other edge of $K$ is parallel to the pivot), with count rows $\binom{r}{i-1}(3^{r-(i-1)},1,2^{r-(i-1)})$ at $1\le i\le r+1$ and $0$ elsewhere.

For any collection of admissible comparisons $(A_r,D_r,B_r)$ satisfying $B_r\le\Theta\sqrt{A_r D_r}$ and weights $u_r,v_r,w_r\ge 0$ with $u_r v_r\ge w_r^2$, Cauchy--Schwarz yields
\begin{equation}\label{eq:cs-family}
 \sum_r w_r B_r\ \le\ \Theta\sqrt{\left(\sum_r u_r A_r\right)\left(\sum_r v_r D_r\right)},
\end{equation}
which remains valid when each $(A_r,D_r,B_r)$ is an orbit average. Routine \file{cut4} in \file{verify_simple_graphs.py} stores four triples $(u_r,v_r,w_r)$ for $r=0,1,2,3$ as integers with denominator $10^{12}$ such that subtracting the combined comparison rows from the target rows yields strictly positive prefix sums on the $A$-axis, strictly positive suffix sums on the $D$-axis, and strictly negative entries on the $B$-axis. Writing any nonnegative nonincreasing vector $(a_1,\dots,a_4)$ as a nonnegative combination of prefix step vectors (and $(d_1,\dots,d_4)$ of suffix step vectors), using $a_1>0$ and $b_1>0$, gives $\sum w_r B_r>B(S(H))$, $\sum u_r A_r<A(S(H))$, and $\sum v_r D_r\le D(S(H))$, contradicting~\eqref{eq:cs-family} with $\Theta=1<W(S(H))$.

Therefore $K$ cannot be a forest. Since $K$ is a simple bipartite graph with four edges, its four edges form a $4$-cycle in $H$; in particular, no vertex has degree $4$, so $\delta(H)\ge 5$. Finally, for any $v\in V(H)$ with $\deg(v)\le 8$, the graph $H-v$ is connected because $H$ is $2$-connected. A bridge of $H-v$ partitions the star of $v$ into two groups, each of size at least $3$ (otherwise one group plus the bridge forms a cut of size at most $3$). A group of size $3$ together with the bridge would form a $4$-edge cut containing three edges incident to $v$, impossible for a $4$-cycle. Thus the only bridge case has $\deg(v)=8$ with split $4+4$, where every edge at $v$ lies in a $5$-edge cut, giving $\mu_v>8(0.2649)=2.1192>2+8/80$.
\end{proof}

\section{Exact axis cones, resistance moments, and star certificates}\label{sec:stars}

Continuing with the minimal counterexample $S(H)$, fix a vertex $v\in V(H)$ with $\deg(v)\le 8$ such that $H-v$ is connected and bridgeless (the lone bridge case is already settled by Lemma~\ref{lem:cut4}). Call each distinct neighbor of $v$ in $H$ a \emph{site}. A single incident edge in $H$ becomes an $\typ S$-arm (one $2$-edge path) in $S(H)$, whereas a parallel pair in $H$ becomes a $\typ T$-arm (two $2$-edge paths in parallel). Let $n_T$ be the number of $\typ T$-sites and $n_S$ the number of $\typ S$-sites, so there are $n=n_T+n_S$ sites in total and $\deg(v)=2n_T+n_S$. Deleting $v$ and its incident paths from $S(H)$ leaves a connected bridgeless simple exterior $F$ in which the $n$ sites are pairwise nonadjacent.

\subsection{Exterior vectors and finitely generated cones}\label{subsec:cones}

For each set partition $\pi$ of the $n$ sites, let $F/\pi$ denote the multigraph obtained from $F$ by identifying all vertices within each block of $\pi$ while retaining all edges, and define
\[
 a_\pi=A(F/\pi),\qquad d_\pi=D(F/\pi),\qquad b_\pi=B(F/\pi).
\]
Write $\emptyset$ for the discrete partition (all blocks singletons) and $\mathrm{rk}(\pi)=n-|\pi|$ for the rank of $\pi$. Averaging these vectors over all permutations of the sites preserving the two types ($\typ T$ and $\typ S$) groups set partitions into symmetry orbits indexed by the unordered multiset of pairs of $(\typ T,\typ S)$-site counts in their nonsingleton blocks.

The next lemma shows that regardless of the size of $F$, its averaged $(a_\pi)$ and $(d_\pi)$ vectors lie inside explicit finitely generated convex cones.

\begin{lemma}[Finitely generated axis cones]\label{lem:cones}
For any connected bridgeless exterior $F$ with $n$ marked sites:
\begin{enumerate}
\item[(a)] The orbit-averaged vector $(a_\pi)$ lies in the nonnegative cone generated by the corresponding orbit-averaged vectors of all simple (possibly disconnected) graphs on the $n$ sites.
\item[(b)] The orbit-averaged vector $(d_\pi)$ lies in the nonnegative cone generated by the corresponding orbit-averaged vectors of all trees whose vertices carry the $n$ sites as labels (allowing multiple labels on a single vertex) and in which every unlabeled vertex has degree at least $3$.
\end{enumerate}
\end{lemma}

\begin{proof}
(a) Repeatedly expand any edge of $F$ having at least one non-site endpoint simultaneously in all quotients $F/\pi$ by deletion and contraction; as noted in Lemma~\ref{lem:common}, $A(N)=A(N\del e)+A(N/e)$ remains valid on bridges. Any loop kills every quotient; no contraction merges two sites; once only edges joining sites remain, suppressing parallel copies leaves $A$ unchanged. Every surviving leaf is therefore a simple graph on the $n$ sites.

(b) Repeatedly expand any non-bridge edge of $F$ simultaneously in all quotients $F/\pi$ by deletion and contraction. In any quotient $F/\pi$, such an edge is either a non-bridge (so deletion and contraction add) or a loop (where $D(N\del e)=D(N/e)=D(N)/2$, so deletion and contraction still add). Whenever a loop appears in the current graph, remove it and multiply the weight by $2$. Every branch stays connected and terminates at a tree carrying the $n$ sites as labels. An unlabeled leaf forces every quotient to have a bridge ($D=0$), and suppressing an unlabeled degree-$2$ vertex preserves every $D(T/\pi)$ by the path formula (even when its two incident paths end at the same identified vertex, because a subdivided loop and a loop both have $D=2$). Thus only trees whose unlabeled vertices all have degree at least $3$ survive with nonzero contribution.
\end{proof}

Both generator families are enumerated exhaustively in \file{verify_simple_graphs.py} (and independently by a second algorithm in \file{independent_check_simple_graphs.py}): simple graphs on $n$ vertices by recursively adjoining a vertex of maximum degree and canonizing full adjacency codes (\file{graphs}, \file{raw_graphs}), and labeled trees by rooting at a labeled vertex (carrying a $\typ T$-label whenever $n_T>0$) and listing unordered child multisets (\file{trees}, \file{colored_trees}). By definition, the generator rows are the orbit averages of $A(L/\pi)$ over simple graphs $L$ and $D(T/\pi)$ over labeled trees $T$; \file{verify_simple_graphs.py} computes them via signed connected-component weights (\file{connected_weights}, \file{tree_weights}, \file{kernel}, \file{axes}), and \file{independent_check_simple_graphs.py} confirms that this fast formula agrees with direct Tutte rank sums on explicit graphs and trees.

\subsection{Inverse-Laplacian moments and multivariate stability}\label{subsec:moments}

To control the spanning-tree vector $(b_\pi)$, ground one vertex of $F$ and let $\mathcal{L}$ be its reduced Laplacian matrix, so $\det(\mathcal{L})=B(F)$ by Kirchhoff's matrix-tree theorem. Let $\Omega$ be the symmetric positive-definite quadratic form induced by $\mathcal{L}^{-1}$ on the $(n-1)$-dimensional zero-sum subspace $\one^\perp\subset\RR^n$ supported on the $n$ sites. For any set partition $\pi$ of the sites, pick a spanning tree on each block $P\in\pi$ and let $\partial_\pi$ be the vertex--edge incidence matrix of the resulting forest. Adjoining these forest edges with formal weights $w_e$, factoring out $\mathcal{L}$, and taking the coefficient of $\prod w_e$ in $\det(\mathcal{L}+\partial_\pi\diag(w)\partial_\pi^\T)$ via $\det(\Id+UV)=\det(\Id+VU)$ gives the Gram determinant identity
\begin{equation}\label{eq:gram}
 b_\pi\ =\ B(F)\,\det(\partial_\pi^\T\,\Omega\,\partial_\pi).
\end{equation}

Decompose $\one^\perp$ into at most three pairwise orthogonal subspaces: the zero-sum subspace on the $\typ T$-sites (dimension $n_1=\max(n_T-1,0)$), the zero-sum subspace on the $\typ S$-sites (dimension $n_2=\max(n_S-1,0)$), and (when $n_T,n_S>0$) the $1$-dimensional contrast line spanned by the vector taking value $n_S$ on $\typ T$-sites and $-n_T$ on $\typ S$-sites (dimension $n_3=1$). Fix an orthonormal basis adapted to these three groups, and identify $\Omega$ with its $(n-1)\times(n-1)$ matrix in this basis. A \emph{tag} $I=(i_1,i_2,i_3)$ records how many basis directions are chosen from each group, with multiplicity $N_I=\prod_g\binom{n_g}{i_g}$. Let $m_I$ be $B(F)$ times the mean principal minor of $\Omega$ over all direction subsets of tag $I$; note that the sum of principal minors of a given tag is invariant under orthogonal changes of basis within each group.

Expanding~\eqref{eq:gram} by double Cauchy--Binet expresses the orbit average $\bar{b}_\pi$ as a linear combination of minors of $\Omega$. For every star shape used in this paper (all fifteen words of Proposition~\ref{prop:stars}), routine \file{moment_matrix} verifies in exact arithmetic that every off-diagonal orbit sum vanishes and every diagonal coefficient depends only on the tag $I$ (reflecting Schur's lemma for the irreducible exterior powers of $S_{n_T}\times S_{n_S}$), yielding
\[
 \bar{b}_\pi\ =\ \sum_I M_{I,\pi}\,m_I.
\]
When all $n$ sites have a single type ($n_T=0$), we also need the closed form of $M_{j,\pi}$ for arbitrary $n$ (in particular $n=8$, without enumerating the eight-site moment matrix).

\begin{lemma}[Single-color scalar average]\label{lem:single-color}
When $n_T=0$, the orbit average of~\eqref{eq:gram} at any set partition $\pi$ of rank $j=n-|\pi|$ satisfies
\begin{equation}\label{eq:single-color}
 \bar{b}_\pi\ =\ \frac{\prod_{P\in\pi}|P|}{\binom{n-1}{j}}\,B(F)\,e_j(\Omega),
\end{equation}
where $e_j(\Omega)$ is the $j$-th elementary symmetric polynomial of the eigenvalues of $\Omega$.
\end{lemma}

\begin{proof}
The case $j=0$ is immediate ($\bar{b}_\emptyset=B(F)$). For $j\ge 1$, extend the $S_n$-averaged operator $Q_\pi$ of rank-$j$ incidence-minor products from $\bigwedge^j(\one^\perp)$ to $\bigwedge^j(\RR^n)$ by zero on its orthogonal complement. In the standard exterior basis indexed by $j$-subsets $J\subseteq\{1,\dots,n\}$, any entry indexed by two $j$-subsets differing in at least two positions vanishes because transposing two mismatched indices within one subset reverses the sign while leaving the $S_n$-average invariant. All diagonal entries equal a single constant $\sigma_0$, and all off-diagonal entries differing in one position equal a single constant $\sigma_1$ times the sign of the permutation aligning the differing indices. Because $Q_\pi$ annihilates $\one\wedge\bigwedge^{j-1}(\RR^n)$, contracting the column indexed by $J$ with $\one$ at any $(j-1)$-subset $J\setminus\{i\}$ gives $\sigma_0+(n-j)\sigma_1=0$. Hence $\sigma_0$ uniquely determines $Q_\pi$, which must therefore be a scalar multiple of the orthogonal projection onto $\bigwedge^j(\one^\perp)$. Taking traces determines the scalar: for any spanning forest $\partial_\pi$ on the blocks of $\pi$, leaf removal and Cauchy--Binet give $\det(\partial_\pi^\T\partial_\pi)=\prod_{P\in\pi}|P|$, while the projection has trace $\binom{n-1}{j}$, yielding~\eqref{eq:single-color}.
\end{proof}

Multivariate stability of the determinant polynomial forces the successive ratios of $m_I$ to be monotone across all coordinates.

\begin{lemma}[Monotonicity of moment ratios]\label{lem:monotone}
For every tag $I$ and every unit coordinate vector $e_g$ such that $I+e_g$ is a valid tag, the ratio $m_{I+e_g}/m_I$ is nonincreasing in every coordinate of $I$.
\end{lemma}

\begin{proof}
Assign one complex variable $z_g$ to each direction group $g$ (repeated $n_g$ times on the diagonal block of group $g$), and consider the multivariate polynomial
\[
 P(z)\ :=\ \det\bigl(\Id+\Omega\diag(z)\bigr)\ =\ \frac{1}{B(F)}\sum_I N_I\,m_I\,z^I.
\]
Because $\Omega$ is real symmetric positive definite, $P(z)$ is \emph{real stable}: it has no zero whenever $\operatorname{Im}(z_g)>0$ for all $g$, since $\operatorname{Im}\bigl(\xi^*\Omega^{-1}\xi+\sum_g z_g\|\xi_g\|^2\bigr)>0$ for every nonzero $\xi\in\CC^{n-1}$. By the closure properties of real stable polynomials~\cite{Branden07,BB09,Wagner11}, partial differentiation and real specialization preserve stability (or give the zero polynomial).

Fixing indices in all groups other than $g$ and extracting the coefficient polynomial in $z_g$ yields a univariate real-rooted polynomial of degree exactly $n_g$ (since $\Omega$ is positive definite, its leading principal minor is strictly positive) whose roots are all real and nonpositive; Newton's inequalities then yield $m_{I+2e_g}/m_{I+e_g}\le m_{I+e_g}/m_I$. For two distinct groups $g\ne g'$, differentiating down to $I$ and setting all other variables to zero after coefficient extraction produces a real-stable bivariate polynomial $Q(x,y)$ with $Q(0,0)>0$. Applying the Rayleigh inequality for multiaffine real-stable polynomials~\cite{Branden07,Wagner11} to the polarization of $Q$ (which is multiaffine and real stable by~\cite{BB09}) yields $Q_{xy}(0,0)Q(0,0)\le Q_x(0,0)Q_y(0,0)$ after the group-dimension factors cancel, which simplifies upon dividing by the binomial multiplicities $N_I$ to $m_{I+e_g+e_{g'}}m_I\le m_{I+e_g}m_{I+e_{g'}}$. Iterating gives monotonicity in every coordinate.
\end{proof}

\subsection{Replacement networks and the star certificates}\label{subsec:certs}

A \emph{replacement network} is a union of stars on pairwise disjoint subsets of the $n$ sites, in which each arm has type $\typ C$ (identifying the star center with its site), $\typ S$ (a $2$-edge path), or $\typ T$ (two parallel $2$-edge paths), and every used center has at least two arms. Grouping the Tutte rank sum by whether each arm connects its center to its site gives the exact omission and selection factors:
\begin{center}
\begin{tabular}{@{}lccc@{}}
\toprule
Arm type & $A$ (omit, select) & $D$ (omit, select) & $B$ (omit, select) \\
\midrule
$\typ C$ & $(0,1)$ & $(0,1)$ & $(0,1)$ \\
$\typ S$ & $(3,1)$ & $(1,1)$ & $(2,1)$ \\
$\typ T$ & $(9,5)$ & $(1,3)$ & $(4,4)$ \\
\bottomrule
\end{tabular}
\end{center}
(For a $\typ T$-arm, expanding both parallel paths independently shows that selecting both closes a cycle, giving $6-1=5$ on $A$, $2+1=3$ on $D$, and $2+2=4$ on $B$.) Merging all selected sites at each center and multiplying by $(1,(-1)^\epsilon,\one_{\epsilon=0})$ when $\epsilon$ centers receive no selection yields the exact $(A,D,B)$ rows of any network (\file{network}). Weighting each term of the target star by its number of selected $\typ T$-arms or $\typ S$-arms produces the two \emph{event rows} $\mathbf{r}_T,\mathbf{r}_S$, whose ratios to $B_0$ equal the sums of $p_e$ over all $\typ T$-arms and over all $\typ S$-arms, respectively.

Because every replacement network uses each site at most once and assigns private middle vertices to all paths, it has no loops and no parallel edges apart from digon blocks created when $\typ C$-arms identify the endpoints of an existing subdivided path of $F$. Deleting any such digon blocks leaves a simple admissible graph (identification cannot create a bridge inside the connected bridgeless exterior $F$, and every new path closes a cycle through $F$). Every replacement network used in this paper has strictly smaller total edge cost than the target star ($0$, $2$, $4$ edges of $S(H)$ for arms of type $\typ C$, $\typ S$, $\typ T$). Thus every comparison graph is a simple admissible graph with strictly fewer edges than $S(H)$, so minimality gives $B_i\le\sqrt{A_iD_i}$ on each member of its symmetry orbit. Because $B_0>\sqrt{A_0D_0}$, applying~\eqref{eq:cs-family} yields
\begin{equation}\label{eq:comp}
 \frac{B_i}{B_0}\ \le\ \sqrt{\frac{A_i}{A_0}\cdot\frac{D_i}{D_0}}
\end{equation}
for every orbit-averaged comparison $(A_i,D_i,B_i)$.

\begin{proposition}[Star certificates]\label{prop:stars}
In the core $H$ of $S(H)$,
\begin{enumerate}
\item[(a)] no vertex has degree $5$ or $6$ (star words $\typ S^5,\typ S^6,\typ{TS}^3,\typ T^2\typ S,\typ{TS}^4,\typ T^2\typ S^2,\typ T^3$, together with the redundant check $\typ S^4$);
\item[(b)] every degree-$7$ vertex with a repeated neighbor ($\typ{TS}^5,\typ T^2\typ S^3,\typ T^3\typ S$) satisfies $\mu_v>2$;
\item[(c)] every degree-$8$ vertex with a repeated neighbor ($\typ{TS}^6,\typ T^2\typ S^4,\typ T^3\typ S^2,\typ T^4$) satisfies $\mu_v>2+n_S/80$.
\end{enumerate}
\end{proposition}

\begin{proof}
In part~(c), if $H-v$ has a bridge, Lemma~\ref{lem:cut4} already gives $\mu_v>2.1192>2+n_S/80$. We may therefore assume that $H-v$ is connected and bridgeless in all cases.

For each of the $15$ star words ($14$ necessary words plus the redundant $\typ S^4$), let $b_{0,I}$ be the coefficient of $m_I$ in the target count $B_0$, and define normalized weights $y_I:=b_{0,I}m_I/B_0\ge 0$, so $\sum_I y_I=1$. Routine \file{check_tree} verifies that $b_{0,I}>0$ for all $I$ and that $(b_{0,I+e_g}/N_{I+e_g})/(b_{0,I}/N_I)$ is independent of $I$ for every unit step $e_g$; hence the ratio monotonicity of Lemma~\ref{lem:monotone} transfers directly to $(y_{J+e_g}/N_{J+e_g})/(y_J/N_J)$.

Assume toward a contradiction that the claimed bound $\mu_v>\Lambda$ fails. For degrees $4$--$6$, take $\Lambda=5/2$: the assumption $\mu_v\le\Lambda$ holds automatically because $\mu_v<0.56\,n_T+0.4\,n_S\le 2.4$, so a contradiction excludes every such vertex. Take $\Lambda=2$ for degree $7$ and $\Lambda=2+n_S/80$ for degree $8$. By~\eqref{eq:pe-bounds} and the cut-size-$8$ lower bound of Section~\ref{sec:cuts} (valid since $\deg(v)\le 8$), the five normalized rows
\[
 \mathbf{r}_T+\mathbf{r}_S-\Lambda,\qquad 0.453\,n_T-\mathbf{r}_T,\qquad \mathbf{r}_T-0.56\,n_T,\qquad 0.2309\,n_S-\mathbf{r}_S,\qquad \mathbf{r}_S-0.4\,n_S
\]
are all nonpositive when evaluated on $y$: here $0.453=2\times 0.2265$, $0.56=2\times 7/25$, $0.2309$ is the $h=8$ lower bound on single edges, and $0.4=2/5$.

The table \file{STAR_CERTIFICATES} in \file{verify_simple_graphs.py} stores an exact rational decision tree for each of the $15$ star words ($44$ leaves and $206$ comparison entries, using $95$ distinct replacement strings across $124$ word--string pairs). Each internal node branches on a rational threshold $\theta$ comparing $y_{I+e_g}/N_{I+e_g}$ against $\theta y_I/N_I$: by monotonicity of the ratios $(y_{J+e_g}/N_{J+e_g})/(y_J/N_J)$, either $\theta y_J/N_J-y_{J+e_g}/N_{J+e_g}\le 0$ for all $J\le I$ or $y_{J+e_g}/N_{J+e_g}-\theta y_J/N_J\le 0$ for all $J\ge I$, so the two branches exhaust all cases. At each leaf, positive integer weights $(u_i,v_i,w_i)$ satisfying $u_i v_i\ge w_i^2$ and nonnegative multipliers $\eta_j\ge 0$ on the accumulated nonpositive rows $\rho_j$ satisfy, via~\eqref{eq:comp} and $2w_i\sqrt{(A_i/A_0)(D_i/D_0)}\le u_i(A_i/A_0)+v_i(D_i/D_0)$,
\begin{equation}\label{eq:leaf}
 2\sum_i w_i\,\frac{B_i}{B_0}+\sum_j \eta_j\,\rho_j y\ \le\ \sum_i u_i\,\frac{A_i}{A_0}+\sum_i v_i\,\frac{D_i}{D_0}.
\end{equation}
On the left-hand side of~\eqref{eq:leaf}, since $\sum_I y_I=1$ and $y_I\ge 0$, the linear form is bounded below by its minimum coefficient over all tags $I$. On the right-hand side, Lemma~\ref{lem:cones} bounds each ratio by its maximum over the finite sets of simple-graph and labeled-tree rows, provided every target denominator is strictly positive on every row. Routine \file{check_tree} verifies in exact rational arithmetic that every target denominator is strictly positive and that the minimum left-hand coefficient strictly exceeds the sum of the two right-hand maxima at all $44$ leaves. This contradiction proves Proposition~\ref{prop:stars}.
\end{proof}

\section{Seven and eight distinct neighbors and discharging}\label{sec:discharging}

Continuing with the minimal counterexample $S(H)$, Lemma~\ref{lem:cut4} and Proposition~\ref{prop:stars} show that $\delta(H)\ge 7$ and settle every degree-$7$ and degree-$8$ vertex with a repeated neighbor. It remains to bound $\mu_v$ at vertices of degree $7$ and $8$ whose neighbors in $H$ are all distinct ($n_T=0$, $n=n_S\in\{7,8\}$).

\subsection{Bernoulli degree distribution and shifted-binomial minimization}\label{subsec:bernoulli}

At a star with $n$ distinct $\typ S$-arms and connected bridgeless exterior $F$, let $\deg_T(v)$ be the number of complete subdivided paths at $v$ in a uniformly random spanning tree of $S(H)$, so $\EE[\deg_T(v)]=\mu_v$, and set $X:=\deg_T(v)-1\in\{0,1,\dots,n-1\}$. Let $\lambda_1,\dots,\lambda_{n-1}>0$ be the eigenvalues of $\Omega$. By Lemma~\ref{lem:single-color}, selecting $t\ge 1$ arms contributes
\[
 \binom{n}{t}2^{n-t}\frac{t}{\binom{n-1}{t-1}}\,B(F)\,e_{t-1}(\Omega)\ =\ n\,2^{n-1}B(F)\cdot 2^{-(t-1)}e_{t-1}(\Omega)
\]
to $B_0$. Summing over $t$ shows that the generating function of $X$ factors completely:
\begin{equation}\label{eq:bernoulli}
 B_0\ =\ n\,2^{n-1}\,B(F)\,\det(\Id+\Omega/2),\qquad
 X\ \overset{d}{=}\ \sum_{i=1}^{n-1}\Bern\!\left(\frac{\lambda_i}{2+\lambda_i}\right)
\end{equation}
with independent summands. In particular, uniformly averaging a matching of $m$ disjoint $2$-edge paths on the $n$ sites has spanning-tree ratio $\EE[\varphi_m^{(n)}(X)]$, where
\begin{equation}\label{eq:matching}
 \varphi_m^{(n)}(j)\ =\ \frac{2^{m+j}\binom{m}{j}}{n\,2^{n-1}\binom{n-1}{j}}\qquad (0\le j\le n-1).
\end{equation}
Indeed, selecting $j$ of the $m$ paths gives $\binom{m}{j}$ choices, factor $2^{m-j}$ from the $m-j$ incomplete paths, block-size product $2^j$ from Lemma~\ref{lem:single-color}, and another factor $2^j$ when converting $e_j(\Omega)/\det(\Id+\Omega/2)$ into $\PP(X=j)$.

The next lemma reduces minimizing $\EE[\varphi(X)]$ over independent Bernoulli sums with constrained mean to a finite set of shifted-binomial laws.

\begin{lemma}[Shifted-binomial extremal rule]\label{lem:extremal}
Let $X=\sum_{i=1}^{n-1}\Bern(\xi_i)$ be a sum of independent Bernoulli variables with $\xi_i\in[0,1]$, and let $\varphi:\{0,\dots,n-1\}\to\RR$.
\begin{enumerate}
\item[(a)] At any fixed mean $\EE[X]=\nu$, the minimum of $\EE[\varphi(X)]$ is attained when some parameters equal $0$, some equal $1$, and all remaining parameters are equal.
\item[(b)] Over any closed interval $\nu\in[\nu_{\min},\nu_{\max}]$, the minimum of $\EE[\varphi(X)]$ is attained either at $\nu\in\{\nu_{\min},\nu_{\max}\}$ (in the form of~(a)) or at an integer mean $\nu\in[\nu_{\min},\nu_{\max}]$ with every $\xi_i\in\{0,1\}$.
\item[(c)] If $\varphi$ is nonincreasing and $\nu\le\nu_{\max}$, then the minimum is attained at $\nu=\nu_{\max}$ in the form of~(a).
\end{enumerate}
\end{lemma}

\begin{proof}
(a) Among all minimizers at fixed mean $\nu$, choose one with the largest number of endpoint parameters in $\{0,1\}$. Suppose two interior parameters $\xi_1,\xi_2\in(0,1)$ were distinct. Holding all other parameters and the sum $\xi_1+\xi_2$ fixed, independence writes $\EE[\varphi(X)]=c_0+c_2\xi_1\xi_2$. If $c_2<0$, equalizing $\xi_1$ and $\xi_2$ strictly increases $\xi_1\xi_2$ and strictly decreases $\EE[\varphi(X)]$, a contradiction. If $c_2>0$, moving $(\xi_1,\xi_2)$ apart until one parameter reaches $\{0,1\}$ strictly decreases $\xi_1\xi_2$ and strictly decreases $\EE[\varphi(X)]$, a contradiction. If $c_2=0$, moving $(\xi_1,\xi_2)$ to the boundary keeps $\EE[\varphi(X)]$ unchanged while increasing the number of endpoint parameters, again a contradiction.

(b) If a minimizer at an interior mean $\nu\in(\nu_{\min},\nu_{\max})$ has a fractional parameter $\xi_i\in(0,1)$, varying $\xi_i$ alone keeps $\EE[\varphi(X)]$ affine and moves without increase until either $\nu$ hits an endpoint of $[\nu_{\min},\nu_{\max}]$ or $\xi_i$ reaches $\{0,1\}$; repeating eliminates all fractional parameters at interior means.

(c) Increasing any parameter $\xi_i$ stochastically increases $X$, which cannot increase $\EE[\varphi(X)]$ when $\varphi$ is nonincreasing.
\end{proof}

\subsection{Seven distinct neighbors and cut compensation}\label{subsec:seven}

For single-color orbit averages in this section, denote a partition orbit by the bracketed multiset of its nonsingleton block sizes (and $\emptyset$ for the discrete partition), writing $a_{[i]}$, $a_{[2^j]}$, $a_{[2,4]}$, and similarly for $d$. Grouping the rank sum by the number of completely selected arms yields the target rows at $n$ distinct sites:
\[
 A_0\ =\ (3^n+n3^{n-1})a_\emptyset+\sum_{i=2}^n\binom{n}{i}3^{n-i}a_{[i]},\qquad
 D_0\ =\ (n-1)d_\emptyset+\sum_{i=2}^n\binom{n}{i}d_{[i]},
\]
and a uniform matching of $m$ disjoint two-edge paths has rows $\sum_{j=0}^m\binom{m}{j}3^{m-j}a_{[2^j]}$ and $\sum_{j=0}^m\binom{m}{j}d_{[2^j]}$.

At a degree-$7$ vertex $v$ with $7$ distinct neighbors, we found no certificate from purely local comparisons proving $\mu_v>2$. Instead, we exploit the degrees of its neighbors: every neighbor of $v$ of degree $7$ in $H$ drops to degree $6$ in $H-v$, creating a $6$-edge cut in the exterior that forces $d_{[4]}$ to grow strictly faster than $d_{[3]}$.

\begin{proposition}[Seven-site compensation]\label{prop:seven}
Let $v\in V(H)$ have $7$ distinct neighbors in $H$, of which $k$ have degree at least $8$ in $H$. Then
\begin{equation}\label{eq:seven}
 \mu_v\ >\ 2-\frac{k}{80}.
\end{equation}
\end{proposition}

\begin{proof}
Since $\deg(v)=7$, Lemma~\ref{lem:cut4} shows that $H-v$, and hence the exterior $F$, is connected and bridgeless. Because every arm at $v$ is single and $\delta(H)\ge 7$, each of the $7-k$ neighbors of $v$ having degree $7$ in $H$ has degree $6$ in $H-v$, hence degree $6$ in the exterior $F$. Fix any triple $\mathrm{Tr}$ of the $7$ sites; identifying the three vertices of $\mathrm{Tr}$ leaves a connected graph $F/\mathrm{Tr}$. At least $(4-k)_+:=\max(4-k,0)$ of the four sites outside $\mathrm{Tr}$ have degree $6$ in $F$, so their six incident paths form a $6$-edge cut in $F/\mathrm{Tr}$ separating that site from the merged triple. By Lemma~\ref{lem:cut}(b), identifying such a site with $\mathrm{Tr}$ multiplies $D$ by at least $32/31$, while identifying any remaining site cannot decrease $D$. Averaging uniformly over all triples $\mathrm{Tr}$ and all four outside sites produces a uniformly random $4$-subset of the $7$ sites, giving
\begin{equation}\label{eq:d4-d3}
 d_{[4]}\ \ge\ \zeta_k\,d_{[3]},\qquad \zeta_k\ :=\ 1+\frac{(4-k)_+}{124}.
\end{equation}

We combine three uniform simple replacement comparisons on the $7$ sites (note $7\cdot 2^6=448$):
\begin{enumerate}
\item a uniform matching of $3$ disjoint $2$-edge paths, with spanning-tree row $\phi_1=\varphi_3^{(7)}$ from~\eqref{eq:matching};
\item identifying $4$ sites and attaching a $2$-edge path between two of the remaining $3$ sites, with count rows $(3a_{[4]}+a_{[2,4]},\,d_{[4]}+d_{[2,4]})$ and spanning-tree row
\[
 \phi_2\ =\ \frac{1}{448}\!\left(0,0,0,\frac{64}{20},\frac{128}{15},0,0\right);
\]
\item identifying $5$ sites, with count rows $(a_{[5]},\,d_{[5]})$ and spanning-tree row
\[
 \phi_3\ =\ \frac{1}{448}\!\left(0,0,0,0,\frac{80}{15},0,0\right).
\]
\end{enumerate}
(The entries of $\phi_2$ and $\phi_3$ follow directly from Lemma~\ref{lem:single-color} and~\eqref{eq:bernoulli}: identifying $4$ sites gives rank $3$ and block factor $4$, omitting the extra path gives factor $2$, and selecting it adds a block of size $2$.) Introduce the exact rational weights
\[
 \omega\ =\ 10^{-8}(4214012,\,817007,\,99915),\qquad \gamma\ =\ 10^{-5}(33435,\,273735,\,764548),
\]
together with the values of $\zeta_k$ and $\kappa_k$ listed below:
\begin{center}
\begin{tabular}{@{}lcccccccc@{}}
\toprule
$k$ & $0$ & $1$ & $2$ & $3$ & $4$ & $5$ & $6$ & $7$ \\
\midrule
$124(\zeta_k-1)$ & $4$ & $3$ & $2$ & $1$ & $0$ & $0$ & $0$ & $0$ \\
$10^4\kappa_k$ & $4823$ & $4852$ & $4881$ & $4910$ & $0$ & $0$ & $0$ & $0$ \\
\bottomrule
\end{tabular}
\end{center}
Define the two finite cone maxima (scaled by $4^7$ and $126$, the values of $A_0$ and $D_0$ on the all-ones vector)
\[
 M^A\ :=\ 4^7\max_a\frac{\sum_{i=1}^3 \omega_i\gamma_i A_i}{A_0},\qquad
 M_k^D\ :=\ 126\max_d\frac{\sum_{i=1}^3(\omega_i/\gamma_i)D_i+\kappa_k(d_{[4]}-\zeta_k d_{[3]})}{D_0},
\]
taken over the rows of Lemma~\ref{lem:cones} on $7$ sites: the $1{,}044$ simple graphs yield $939$ distinct orbit-averaged rows, and the labeled trees yield $302$ distinct rows.

For each comparison $i\in\{1,2,3\}$,~\eqref{eq:comp} and the arithmetic--geometric mean inequality give
\[
 2\sqrt{4^7\cdot 126}\,\frac{B_i}{B_0}\ \le\ 4^7\gamma_i\,\frac{A_i}{A_0}+\frac{126}{\gamma_i}\,\frac{D_i}{D_0}.
\]
Multiply by $\omega_i$ and sum over $i=1,2,3$. By~\eqref{eq:d4-d3} and $\kappa_k\ge 0$, the term $126\,\kappa_k(d_{[4]}-\zeta_k d_{[3]})/D_0$ is nonnegative for the exterior $F$; adding it to the right-hand side and bounding the $A$- and $D$-ratios by Lemma~\ref{lem:cones} gives
\[
 2\sqrt{4^7\cdot 126}\,\EE\!\left[\sum_{i=1}^3 \omega_i \phi_i(X)\right]\ \le\ M^A+M_k^D.
\]
The combined spanning-tree row $\sum_{i=1}^3\omega_i\phi_i$ is nonnegative (all entries and weights are nonnegative) and, as verified by routine \file{seven} in \file{verify_simple_graphs.py}, nonincreasing. If~\eqref{eq:seven} failed, then $\EE[X]\le 1-k/80$, and routine \file{seven} confirms in exact rational arithmetic that the shifted-binomial minimum of Lemma~\ref{lem:extremal}(c) at mean $1-k/80$ satisfies
\[
 4\cdot 4^7\cdot 126\,\Bigl(\EE\!\left[\textstyle\sum_{i=1}^3\omega_i\phi_i(X)\right]\Bigr)^2\ >\ (M^A+M_k^D)^2
\]
strictly for every $k\in\{0,1,\dots,7\}$. Because the left-hand expectation is nonnegative, squaring is valid and gives a contradiction, proving~\eqref{eq:seven}.
\end{proof}

\subsection{Eight distinct neighbors via seven-label marginals}\label{subsec:eight}

At a degree-$8$ vertex with $8$ distinct neighbors, we compare against a uniform $4$-matching. Two harmless relaxations on the acyclic axis reduce the $A$-ratio to the $939$ seven-site graph rows already computed above.

\begin{proposition}[Eight-site surplus]\label{prop:eight}
Let $v\in V(H)$ have $8$ distinct neighbors in $H$. Then $\mu_v>2+8/80=2.1$.
\end{proposition}

\begin{proof}
If $H-v$ has a bridge, Lemma~\ref{lem:cut4} already gives $\mu_v>2.1192>2.1$. Assume therefore that $H-v$ is connected and bridgeless. Compare the target star against a uniform matching of $m=4$ disjoint $2$-edge paths on the $8$ sites, with counts $(A_1,D_1)$ and spanning-tree row $\varphi_4^{(8)}$ from~\eqref{eq:matching}. On the acyclic axis, forgetting the fourth merged pair gives $a_{[2,2,2,2]}\le a_{[2,2,2]}$ (identifying vertices cannot increase $A$), and dropping the nonnegative term $a_{[8]}$ from $A_0$ can only increase $A_1/A_0$. Every partition orbit remaining in the relaxed numerator and denominator involves at most $7$ sites. Because each partition of such a type lies in the same number of $7$-element subsets of the $8$ sites, its orbit average over all $8$ sites equals the average, over the eight $7$-subsets, of its orbit average within each $7$-subset. Applying Lemma~\ref{lem:cones}(a) to each $7$-subset (leaving the eighth site unmarked) bounds the relaxed acyclic ratio by its maximum over the $939$ distinct seven-site simple-graph rows, while on the cyclic axis we maximize over all $1{,}201$ distinct eight-site labeled-tree rows of Lemma~\ref{lem:cones}(b). Exact rational evaluation in routine \file{eight} verifies
\[
 \frac{A_1}{A_0}\ <\ \frac{4411}{10^6},\qquad \frac{D_1}{D_0}\ \le\ \frac{16}{254}.
\]
Suppose toward a contradiction that $\mu_v\le 2.1$, so $\EE[X]\le 1.1$. Note that $\varphi_4^{(8)}(0)<\varphi_4^{(8)}(1)$, so Lemma~\ref{lem:extremal}(c) does not apply and a lower bound on $\EE[X]$ is required. Because every edge at $v$ lies in the $8$-edge star cut of $v$, the cut-size-$8$ lower bound of Section~\ref{sec:cuts} gives $\mu_v>8(0.2309)=1.8472$, hence $\EE[X]\in(0.8472,1.1]$. By Lemma~\ref{lem:extremal}(b), the minimum of $\EE[\varphi_4^{(8)}(X)]$ over $[0.8472,1.1]$ is attained at mean $0.8472$, $1$, or $1.1$. Routine \file{eight} confirms in exact rational arithmetic that the squared minimum at all three means strictly exceeds the product of the two computed maxima (and in fact also exceeds $(4411/10^6)(16/254)$), contradicting~\eqref{eq:comp} since $\varphi_4^{(8)}$ is nonnegative.
\end{proof}

\subsection{Discharging and completion of the proof}\label{subsec:discharge}

\begin{proof}[Proof of Theorem~\ref{thm:main}]
By Lemma~\ref{lem:cut4} and Proposition~\ref{prop:stars}(a), every vertex of the core $H$ has degree at least $7$. Assign each vertex $v\in V(H)$ initial charge $\mu_v$. Whenever an edge $e=uv$ of $H$ is a single edge (not part of a parallel pair) joining a vertex $u$ of degree at least $8$ to a vertex $v$ of degree $7$ whose $7$ neighbors in $H$ are all distinct, transfer charge $1/80$ from $u$ to $v$. We check that every vertex finishes with final charge strictly greater than $2$:
\begin{itemize}
\item \emph{Degree $7$:} If $v$ has a repeated neighbor, it sends no charge and satisfies $\mu_v>2$ by Proposition~\ref{prop:stars}(b). If its $7$ neighbors are distinct and $k$ of them have degree at least $8$, then every edge joining $v$ to such a neighbor is single, so $v$ receives $k/80$ and finishes with $\mu_v+k/80>2$ by Proposition~\ref{prop:seven}.
\item \emph{Degree $8$:} Because charge moves only along single edges, $v$ loses at most $n_S/80$. Proposition~\ref{prop:stars}(c) (repeated neighbor) and Proposition~\ref{prop:eight} ($8$ distinct neighbors), together with Lemma~\ref{lem:cut4} in the $4+4$ bridge case, ensure $\mu_v-n_S/80>2$.
\item \emph{Degree $9$:} Every incident edge along which $v$ transfers $1/80$ leads to a degree-$7$ neighbor and therefore lies in a $7$-edge cut, retaining more than $0.2355-1/80=0.2230>2/9$; every non-transfer edge retains more than $0.2265>2/9$. Summing over all $9$ incident edges yields final charge strictly above $2$.
\item \emph{Degree $\deg(v)\ge 10$:} Every incident edge retains more than $0.2265-1/80=0.2140>2/10\ge 2/\deg(v)$, so the final charge exceeds $2$.
\end{itemize}
Because discharging preserves the total charge, summing over all vertices gives
\[
 \sum_{v\in V(H)}\mu_v\ >\ 2\,|V(H)|,
\]
contradicting~\eqref{eq:sum-mu}. This establishes~\eqref{eq:weighted} for every finite admissible multigraph $G$, and in particular~\eqref{eq:mw} for every finite bridgeless simple graph.
\end{proof}

\section{Exact computational verification}\label{sec:verification}

Every finite scalar inequality, cone enumeration, moment-matrix symmetry check, decision-tree leaf inequality, and shifted-binomial minimization in Sections~\ref{sec:reduction}--\ref{sec:discharging} is verified in exact integer and rational arithmetic (\file{int} and \file{fractions.Fraction}, Python~3.10+ standard library only, with no floating-point arithmetic in any assertion) by two separately written standalone scripts included as ancillary files.

In the table \file{STAR_CERTIFICATES}, each replacement network is encoded as a string of three-character arm triples (site digit, center digit, arm letter $\typ C,\typ S,\typ T$), with $\typ T$-sites numbered from $0$ first; for example, \file{04C14S} attaches center $4$ to site $0$ by a $\typ C$-arm and to site $1$ by an $\typ S$-arm, while the empty string represents the bare exterior $F$ ($11$ of the $124$ word--string pairs). Across all checks, the tightest relative margins are $1/1680$ in the $j=1,k=1$ corner test, $5.5\times 10^{-5}$ at the $\typ T^3\typ S^2$ certificate leaf, $0.17\%$ in the seven-site check, and $1.1\%$ in the eight-site check; because every assertion runs in exact rational arithmetic, no rounding error can occur.

\begin{itemize}
\item \file{verify_simple_graphs.py} (runs in under one minute via \file{python3 -E -S -B} \file{verify_simple_graphs.py}, exit status~$0$): verifies all scalar corners, the $4$-edge forest cut, $939$ seven-site graph rows, $302$ seven-site tree rows, $1{,}201$ eight-site tree rows, all $15$ star certificates ($44$ leaves and $206$ comparisons), and $6$ negative controls. SHA-256 checksum:
\begin{center}
\small\file{ebb2445573fd7d978f7234fed4ea5e1d78caa9e4c3aa33e9e476209999e90949}
\end{center}
\item \file{independent_check_simple_graphs.py} (exit status~$0$, runtime roughly $2$--$4$ minutes via \file{python3 -E -S -B} \file{independent_check_simple_graphs.py}): reimplemented from scratch from the definitions and proofs without importing or executing \file{verify_simple_graphs.py}, running $42$ checks from direct Tutte rank sums through explicit real exteriors, $666$ explicit replacement graphs, seven-label marginals on asymmetric graphs, negative controls, and an AST check confirming that the certificate tables and constants match \file{verify_simple_graphs.py}. SHA-256 checksum:
\begin{center}
\small\file{5424c5a66e6e8937a169524e33afe3fea8146df641416fec9d1a47b8bd048915}
\end{center}
\end{itemize}

\paragraph{Use of AI tools.}
AI tools were used in the preparation of this work. Specifically, Anthropic's Claude models, OpenAI's GPT models, and Google's Gemini models assisted with proof checking, the search for finite rational certificates, cross-checking exact verification scripts, and editorial revisions. All finite inequalities are verified in exact integer and rational arithmetic by the two separately written Python programs listed above. The authors have checked all mathematical arguments and computational verifications and bear full responsibility for all results.

\bibstart
\bibliographystyle{plain}
\bibliography{refs}
\bibfinish
\end{document}